\documentclass[final,onefignum,onetabnum,onealgnum]{siamart251216}
\usepackage{amssymb,mathtools,booktabs,array,graphicx,microtype}
\usepackage{enumitem,needspace,placeins,xurl}
\crefname{algstep}{step}{steps}
\Crefname{algstep}{Step}{Steps}
\newcommand{\dd}{\,\mathrm{d}}

\newcommand{\K}{\mathcal K}
\newcommand{\G}{\mathcal G}
\newcommand{\A}{\mathcal A}
\newcommand{\HH}{\mathcal H}
\newcommand{\LL}{\mathcal L}
\newcommand{\FF}{\mathcal F}
\newcommand{\ii}{\mathrm i}
\newcommand{\RR}{\mathbb R}
\newcommand{\TT}{\mathbb T}
\newcommand{\ZZ}{\mathbb Z}
\newcommand{\dist}{\operatorname{dist}}
\newcommand{\fstar}{\mathrm F^\star}
\newcommand{\ftwo}{\mathrm F_2}
\newcommand{\ntwo}{\mathrm N_2}
\newcommand{\nn}[1]{\lVert #1\rVert}
\newcommand{\pair}[2]{\langle #1,#2\rangle}
\newcommand{\pos}[1]{[#1]_+}
\newcommand{\uu}{\widehat u}

\headers{Fractional Hamilton--Jacobi equations}{C. Cui}
\title{A Posteriori Gradient Error Control for Fourier and Neural Galerkin Approximations of Fractional Hamilton--Jacobi Equations}
\author{Chen Cui\thanks{Yau Mathematical Sciences Center, Tsinghua University, Beijing 100084, China\newline
(\email{chencui@tsinghua.edu.cn}).}}
\hypersetup{pdftitle={A Posteriori Gradient Error Control for Fourier and Neural Galerkin Approximations of Fractional Hamilton--Jacobi Equations},
  pdfauthor={Chen Cui},
  pdfsubject={A posteriori gradient error estimates for sparse Fourier and periodic neural Galerkin approximations},
  pdfkeywords={Fractional Hamilton--Jacobi equations, a posteriori gradient error estimation, sparse Fourier approximation, neural Galerkin method}}

\begin{document}
\maketitle

\begin{abstract}
We derive a posteriori gradient error bounds for Fourier and neural Galerkin approximations of stationary fractional Hamilton--Jacobi equations with a quadratic Hamiltonian on the torus.
Under a local contraction condition, the preconditioned residual defines an $L^2$ ball enclosing the exact gradient.
We analyze nonlinear Petrov--Galerkin solutions and projections of the ball center computed by two preconditioned corrections.
The ball yields sharp tests for trial spaces and an error budget for enrichment.
This budget determines how much energy new Fourier modes or periodic neurons must capture to certify a prescribed relative tolerance.
At fixed accuracy, we exhibit loads requiring a bounded number of periodic ridges and arbitrarily many Fourier pairs.
Products of analytic periodic profiles capture oblique interactions and admit closed-form gradient inner products, avoiding high-dimensional quadrature.
On $35$ problems at matched gradient accuracy, the neural projection used $87.0\%$ fewer real output coefficients than the two-step Fourier projection.
Faster value and gradient evaluation at $32{,}768$ points per problem reduced total runtime by $31.6\%$.
In two $128$-dimensional families, coefficient savings remained near $82\%$, accompanied by a $4.5\times$ total-time speedup over nonlinear Fourier--Galerkin under strong directional coupling.
\end{abstract}



\section{Introduction}\label{sec:hj-intro}

Fractional Hamilton--Jacobi equations arise in stochastic control with L\'evy noise and in mean field games~\cite{hjCesaroni,hjCEJ,frCG}.
On the torus $\TT^d=(\RR/2\pi\ZZ)^d$, we consider the discounted stationary equation
\begin{equation}\label{eq:model}
 \FF(u):=\LL u+\tfrac12|\nabla u|^2-f=0,\qquad
 \LL=I+\nu(-\Delta)^s+b\cdot\nabla ,
 \quad \tfrac12<s<1,\quad \nu>0 ,
\end{equation}
where $b\in\RR^d$ is a constant drift and $f$ is a nonconstant real trigonometric polynomial.
Since $(b+\alpha)\cdot p-|\alpha|^2/2$ attains its maximum over $\alpha\in\RR^d$ at $\alpha=p$, the gradient $\nabla u$ gives the optimal feedback law.
For a prescribed tolerance $0<\tau<1$, we therefore seek an approximation $v$ for which we can certify
\begin{equation}\label{eq:goal}
 \nn{\nabla u-\nabla v}_2\le\tau\nn{\nabla u}_2 ,
\end{equation}
accounting for repeated evaluations of $\nabla v$ in the total computational cost.

While the regularity and nonlocal transport properties of~\cref{eq:model} have been extensively studied~\cite{frBLT,frGoffi,frSil}, existing numerical methods largely emphasize low-dimensional grids or value-function accuracy rather than high-dimensional gradient certification.
For nonlocal control problems, available discretizations include difference--quadrature schemes~\cite{frBJK}, monotone approximations~\cite{frBCJ,hjCJ}, and schemes based on fractional powers of discrete Laplacians~\cite{frDisc}.
In the stationary first-order setting, Albert et al.~\cite{hjAlbert} derived a posteriori error bounds for the value function in the uniform norm; however, a small error in this norm can still produce a large feedback error whenever the approximation oscillates rapidly.

On the periodic domain $\TT^d$, spectral and sparse Fourier methods offer a natural alternative that avoids tensor grids and diagonalizes the linear operator $\LL$.
Adaptive Fourier--Galerkin methods~\cite{hjCNSV,hjCNV} select active frequencies using marking strategies related to those in adaptive finite element and wavelet methods~\cite{spAxioms,spCDD,spDorfler}, complemented by sparse grids for Hamilton--Jacobi equations~\cite{hjGuo}, spectral solvers for fractional Burgers equations~\cite{hjRP}, and sparse trigonometric approximation and sampling~\cite{hjGI,spPotts,spTemlyakov}.
Nevertheless, two obstacles hinder purely Fourier discretizations when targeting~\cref{eq:goal} in high dimensions.
First, ranking modes by unweighted residual amplitude can misrepresent their contributions to the gradient error: in the two-frequency example of~\cref{eq:twomode}, the Galerkin approximation with the smaller $L^2$ residual incurs twice the gradient error.
Second, the quadratic term $|\nabla u|^2/2$ couples oblique directions, so the interaction of two profiles with $K$ harmonics each can generate up to $2K^2$ frequency pairs, inflating both basis size and repeated nonlinear solve costs.

Periodic ridge functions provide a compact representation in which a single profile captures an entire sequence of harmonics along one direction.
More broadly, neural Galerkin methods construct adapted trial spaces via random sampling~\cite{nnFeature,hjSWS}, greedy selection~\cite{nnGreedy,nnRandomGreedy}, or error-controlled enrichment~\cite{hjAD,nnExtended}; in earlier work on strongly anisotropic diffusion~\cite{hjCui}, the parallel flux error directly guided neural basis construction.
Extending this goal-oriented paradigm to the nonlinear nonlocal equation~\cref{eq:model}, however, poses additional difficulties: the trial space must also capture nonlinear interactions between profiles along different directions, while high-dimensional quadrature and ill-conditioned Gram matrices can easily offset the savings of a smaller basis unless assembly is grid-free and gradient accuracy is rigorously certified.

To address these challenges simultaneously, we develop a unified framework for a posteriori gradient error control across sparse Fourier and periodic neural Galerkin approximations.
Introducing $\K=\nabla\LL^{-1}$ and $\G(x)=\K(f-|x|^2/2)$ rewrites~\cref{eq:model} as the gradient fixed-point equation $\nabla u=\G(\nabla u)$, whose preconditioned defect
\[
 g=-\K\FF(v)=\G(\nabla v)-\nabla v
\]
aligns directly with the gradient error rather than the unweighted equation residual.
Under a computable local contraction condition, $g$ encloses $\nabla u$ in a certified $L^2$ ball $B(C,R)$.
For any trial space $V$ with gradient image $S=\nabla V$ and $L^2$ projection $P_S$, this enclosure unifies the analysis of both the nonlinear Petrov--Galerkin solution $x_S=P_S\G(x_S)$ and the linear center projection $z_S=P_SC$, with the ball radius $R$ determining how accurately the enriched space must approximate $C$ to certify~\cref{eq:goal}.
To avoid repeated nonlinear solves, we construct $C$ from the linear response $\K f$ via two truncated preconditioned corrections; when the load frequencies lie along linearly independent directions, we further compress their oblique cross-interactions using products of analytic periodic profiles whose gradient inner products are evaluated in closed form.

Building on this formulation, we establish our main theoretical, algorithmic, and numerical results.
First, we derive two-sided relative gradient error bounds and two sharp attainability criteria for a given trial space (\cref{thm:ball,thm:space}): one rules out the space for every gradient in the ball, whereas the other guarantees a single approximation valid throughout it.
Second, a common orthogonal decomposition yields quasi-optimality for the nonlinear Petrov--Galerkin approximation together with an error bound for the center projection (\cref{thm:quasi}), and for any fixed $\tau<1/\sqrt m$ we construct finite loads for which $m$ periodic ridges suffice while the required Fourier support grows without bound (\cref{thm:width}).
Third, to make the two-step correction and coupled neural projection practical without high-dimensional quadrature, we derive an explicit second-moment bound for the omitted quadratic term alongside closed-form gradient Gram matrices for the analytic profiles (\cref{lem:square,eq:gram}).
Finally, we compare nonlinear Fourier--Galerkin ($\fstar$) against the two-step Fourier and neural projections ($\ftwo$ and $\ntwo$) at matched gradient errors, isolating both the gain from two-step preconditioned correction and the compression effect of coupled analytic neurons; in both $128$-dimensional test families, $\ntwo$ uses about $82\%$ fewer real output coefficients than $\ftwo$, achieving a $4.5\times$ total-time speedup over $\fstar$ (and matching $\ftwo$) under strong directional coupling while preserving compact representations across both regimes.

The remainder of this paper is organized as follows.
\Cref{sec:setting} introduces the preconditioned residual and establishes local existence under a computable contraction condition.
\Cref{sec:ball,sec:proj} derive the a posteriori bounds and analyze both projections.
\Cref{sec:spaces,sec:alg} describe the trial spaces and the fast assembly procedure.
\Cref{sec:tests} reports the numerical results, and \cref{sec:end} concludes the paper.

\section{The gradient error and the preconditioned residual}\label{sec:setting}

We derive the Fourier weights for the residual and illustrate their role with a two-frequency counterexample.
We then establish local existence and uniqueness.

\subsection{A fixed-point equation for the gradient}
Let $\dd\mu=(2\pi)^{-d}\dd\xi$ denote the normalized Lebesgue measure on $\TT^d$, and write $\widehat v_k=\int v(\xi)e^{-\ii k\cdot\xi}\dd\mu$ for $k\in\ZZ^d$.
Using the spectral definition of the fractional Laplacian on the torus~\cite{frRS}, define
\[
 \ell_k=1+\nu|k|^{2s}+\ii b\cdot k,\qquad
 \K=\nabla\LL^{-1},\qquad
 \G(x)=\K(f-|x|^2/2).
\]
Equip $\HH=\nabla H^1(\TT^d)$ with the real $L^2$ inner product and define the Wiener norm $\nn{x}_{\A}=\sum_k|\widehat x_k|$.
The operator norms of $\K$ on both $L^2$ and $\A$ are bounded by
\begin{equation}\label{eq:gamma}
 \Gamma=\sup_{t\ge0}\frac{t}{1+\nu t^{2s}}
 =\frac{2s-1}{2s}\bigl(\nu(2s-1)\bigr)^{-1/(2s)}.
\end{equation}
In gradient variables, \cref{eq:model} takes the fixed-point form
\begin{equation}\label{eq:fixed}
 y=\G(y),\quad y=\nabla u,\qquad
 \uu_0=\widehat f_0-\tfrac12\nn{y}_2^2 .
\end{equation}
Conversely, if $y\in\HH\cap\A$ satisfies $y=\G(y)$, then $u=\LL^{-1}(f-|y|^2/2)$ solves~\cref{eq:model}.
For any $v\in H^{2s}(\TT^d)$ with $x=\nabla v\in\A$, let $e=y-x$.
The difference of two squares yields
\begin{equation}\label{eq:defect}
 g=\G(x)-x=-\K\FF(v),\qquad e-g=-\tfrac12\K\big((y+x)\cdot e\big).
\end{equation}
The single-frequency gradient indicator is $\eta_k=|\widehat g_k|=|k|\,|\widehat{\FF(v)}_k|/|\ell_k|$, initialized from the linear response $x_0=\K f$.

\subsection{A two-frequency counterexample}
Set $b=0$, $\nu=0.01$, and $s=0.6$, and write $c_j=\cos(j\xi_1)$ and $\ell_j=1+\nu j^{2s}$.
For $u=t(2c_1+c_4)$ with $0<t\le10^{-2}$, the corresponding load is
\[
 f=t(2\ell_1c_1+\ell_4c_4)+t^2(5-c_2+4c_3-4c_5-4c_8).
\]
At the constant Galerkin approximation $v=\widehat f_0$, the unweighted residual amplitudes at frequencies $1$ and $4$ satisfy $t\ell_1>t\ell_4/2$, whereas the gradient indicators reverse this ordering: $\eta_1=t<2t=\eta_4$.
Solving the Galerkin equation in each space $\operatorname{span}\{1,c_j\}$ and using orthogonality (since $|\nabla c_j|^2$ involves only modes $0$ and $2j$) yields
\begin{equation}\label{eq:twomode}
\begin{array}{c|cc}
     & v_1=4t^2+2tc_1 & v_4=t^2+tc_4\\ \hline
  2\nn{\FF(v_j)}_2^2/t^2 &\ell_4^2+48t^2&4\ell_1^2+33t^2\\
  \nn{\nabla(u-v_j)}_2^2/t^2&8&2
\end{array}
\end{equation}
Because $4\ell_1^2-\ell_4^2>15t^2$, $v_1$ achieves a smaller equation residual than $v_4$, yet incurs twice the gradient error.

\subsection{A local solution branch}
Spectral validation of nonlinear equilibria commonly relies on contraction arguments in coefficient space~\cite{hjBreden,spVerify}.
For a gradient field $x\in\HH\cap\A$, each nonzero Fourier coefficient $\widehat x_k$ is parallel to $n_k=k/|k|$.
Writing $a_k=|\widehat x_k|$, define
\[
 W(x)=\min_{\omega}
 \left\{\Big(\sum_{k\ne0}a_k\omega_k\Big)
 \lambda_{\max}\Big(\sum_{k\ne0}\frac{a_k}{\omega_k}n_kn_k^\top\Big)\right\}^{1/2},
\]
where the minimum runs over a finite set of positive weight sequences containing the constant weight $1$ for which both series converge.
The Cauchy--Schwarz inequality gives $\sup_{|p|=1}\sum_k a_k|p\cdot n_k|\le W(x)$.
Applying this estimate modewise to any $z\in\HH\cap\A$ and summing yields
\begin{equation}\label{eq:W}
 \nn{x}_\infty\le W(x),\qquad \nn{x\cdot z}_{\A}\le W(x)\nn{z}_{\A},
 \qquad z\in\HH\cap\A .
\end{equation}

\begin{theorem}[Local existence and branch consistency]\label{thm:local}
Assume that $\lambda=\Gamma W(x)<1$, $\varepsilon\ge\nn{g}_{\A}$, and $2\Gamma\varepsilon<(1-\lambda)^2$, and set
\[
 r_*=\frac{2\varepsilon}{1-\lambda+\sqrt{(1-\lambda)^2-2\Gamma\varepsilon}} .
\]
Then $\G$ has a unique fixed point $y$ in the closed Wiener ball in $\HH\cap\A$ centered at $x$ with radius $r_*$, and $\Gamma\nn{y}_\infty\le\lambda+\Gamma r_*<1$.
Moreover, any two centers satisfying these hypotheses yield the same solution $y$.
\end{theorem}
\begin{proof}
For $\nn{h}_{\A}\le r_*$, \cref{eq:W} gives
\[
 \nn{\G(x+h)-x}_{\A}\le\varepsilon+\lambda r_*+\Gamma r_*^2/2=r_* .
\]
The same bound implies that $\G$ contracts on this ball with factor at most $\lambda+\Gamma r_*<1$, so the Banach fixed-point theorem yields existence and uniqueness.
If two fixed points satisfy $\Gamma\nn{y_j}_\infty\le q_j<1$ ($j=1,2$), subtracting their fixed-point equations gives $\nn{y_1-y_2}_2\le(q_1+q_2)\nn{y_1-y_2}_2/2$, whence $y_1=y_2$.
\end{proof}

Throughout the remainder of the paper, we work on this validated branch and let $q_*<1$ satisfy $\Gamma\nn{y}_\infty\le q_*$.
In particular, whenever $2\Gamma\nn{x_0}_{\A}<1$, applying \cref{thm:local} at $x=0$ yields
\begin{equation}\label{eq:q0}
 \Gamma\nn{y}_{\A}\le q_0:=1-\sqrt{1-2\Gamma\nn{x_0}_{\A}} .
\end{equation}

\section{A posteriori error balls and attainable accuracy}\label{sec:ball}

We enclose the exact gradient in an $L^2$ ball.
Its geometry yields bounds on the current error and two sharp tests for the accuracy attainable in a given space.

\subsection{A posteriori bounds}
\begin{theorem}[A posteriori gradient error ball]\label{thm:ball}
Suppose that $\tfrac12(q_*+\Gamma\nn{x}_\infty)\le\delta<1$ and set $G=\nn{g}_2$.
Then
\begin{align}
 &\nn{e-g}_2\le\delta\nn e_2,\qquad
 \frac{G}{1+\delta}\le\nn e_2\le\frac{G}{1-\delta},\label{eq:abs}\\
 &\frac{G}{\nn{x+g}_2+\delta\nn{x}_2}
 \le\frac{\nn e_2}{\nn y_2}
 \le\frac{G}{\nn{x+g}_2-\delta\nn{x}_2},\label{eq:rel}\\
 &y\in B(C,R),\qquad C=x+\frac{g}{1-\delta^2},\qquad
 R=\frac{\delta G}{1-\delta^2},\label{eq:ball}
\end{align}
where the upper bound in~\cref{eq:rel} holds whenever its denominator is positive.
Furthermore, if $\nn{g-\widetilde g}_2\le E$ and $\nn{\widetilde C-x-\widetilde g/(1-\delta^2)}_2\le\epsilon$, then
\begin{equation}\label{eq:ballapprox}
 y\in B(\widetilde C,\widetilde R),\qquad
 \widetilde R=\frac{\delta\nn{\widetilde g}_2}{1-\delta^2}
                 +\frac{E}{1-\delta}+\epsilon .
\end{equation}
\end{theorem}
\begin{proof}
Combining~\cref{eq:defect} and~\cref{eq:gamma} directly yields~\cref{eq:abs}, and squaring the first inequality in~\cref{eq:abs} and completing the square gives~\cref{eq:ball}.
When $G>0$, the inversion map $J(z)=z/\nn z_2^2$ satisfies $\nn{J(z)-J(w)}_2=\nn{z-w}_2/(\nn z_2\nn w_2)$, so
\[
 \nn{J(e)-J(g)}_2\le\delta/G,\qquad
 \left|\frac{\nn{x+e}_2}{\nn e_2}-\frac{\nn{x+g}_2}{G}\right|
 \le\nn x_2\nn{J(e)-J(g)}_2 .
\]
For $x\ne0$, the second inequality follows by comparing the distances of $J(e)$ and $J(g)$ to $J(-x)$; for $x=0$, both sides vanish.
Taking reciprocals establishes~\cref{eq:rel} when $G>0$, while $G=0$ implies $e=0$ by~\cref{eq:abs}.
Finally, replacing $G$ in~\cref{eq:ball} by $\nn{\widetilde g}_2+E$ and adding the center-shift bound $E/(1-\delta^2)+\epsilon$ yields~\cref{eq:ballapprox}.
\end{proof}

\subsection{Two thresholds for a given space}
Let $B(C,R)\subset\HH$ be any closed ball containing $y$ with $\nn C_2>R$.
For a nonzero closed linear subspace $S\subset\HH$ with orthogonal projection $P_S$, set
\begin{equation}\label{eq:gauge}
 c_S=\nn{P_SC}_2,\qquad t_S=\nn{(I-P_S)C}_2,\qquad
 s_\tau=\sqrt{1-\tau^2},\qquad f_S=s_\tau t_S-\tau c_S .
\end{equation}

\begin{theorem}[Attainable accuracy]\label{thm:space}
For every closed ball $B(C,R)\subset\HH$ with $\nn C_2>R$ and every nonzero closed subspace $S\subset\HH$, the following equivalences hold:
\begin{align}
 \forall\,y'\in B(C,R),\quad \dist(y',S)>\tau\nn{y'}_2
   &\iff f_S>R,\label{eq:no}\\
 \exists\,z\in S,\ \forall\,y'\in B(C,R),\quad \nn{y'-z}_2\le\tau\nn{y'}_2
   &\iff f_S\le -R.\label{eq:yes}
\end{align}
\end{theorem}
\begin{proof}
In the coordinates $(c,t)=(\nn{P_Sy'}_2,\nn{(I-P_S)y'}_2)$, the admissible gradients form the closed cone $s_\tau t\le\tau c$.
By orthogonality, the distance from $C$ to this cone equals $\pos{f_S}$: for $f_S>0$, projecting $(c_S,t_S)$ onto the cone boundary while preserving component directions (or choosing an arbitrary unit vector when a component vanishes) attains this distance.
Thus $B(C,R)$ is disjoint from the cone if and only if $f_S>R$, proving~\cref{eq:no}.

For~\cref{eq:yes}, set $w=z/(1-\tau^2)$.
Completing the square shows that $\nn{y'-z}_2\le\tau\nn{y'}_2$ is equivalent to $y'\in B(w,\tau\nn w_2)$, which encloses $B(C,R)$ if and only if $\nn{C-w}_2-\tau\nn w_2\le-R$.
Minimizing over $S$ gives
\[
 \min_{w\in S}\big(\nn{C-w}_2-\tau\nn w_2\big)
 =\min_{r\ge0}\left(\sqrt{(r-c_S)^2+t_S^2}-\tau r\right)=f_S.
\]
The minimizer is $r=c_S+\tau t_S/s_\tau$ (when $t_S=0$, the objective reduces to $|r-c_S|-\tau r$ and still attains its minimum $-\tau c_S=f_S$ at $r=c_S$).
Whenever $f_S\le-R$, one necessarily has $c_S>0$; setting $w=rP_SC/c_S$ yields the common approximation $z=(1-\tau^2)w=(1-\tau^2+\tau s_\tau t_S/c_S)P_SC\in S$.
\end{proof}

\begin{figure}[htbp]
\centering
\includegraphics[width=.88\linewidth]{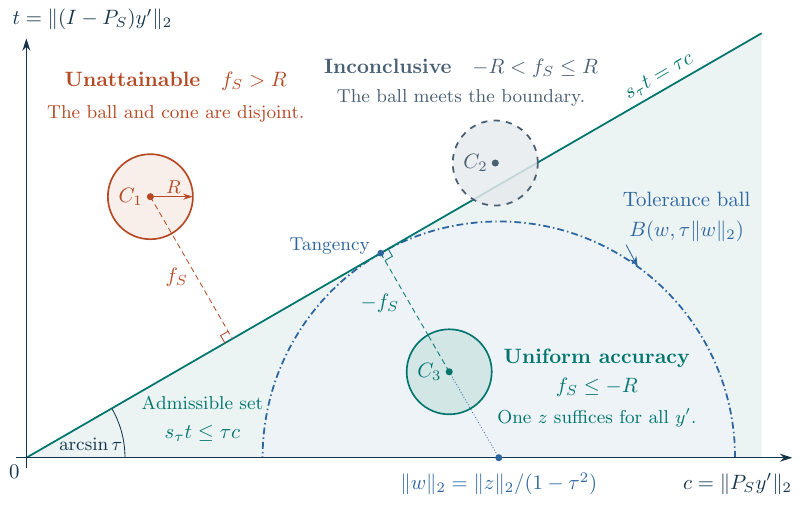}
\caption{Geometric characterization of the dual attainability thresholds in \cref{thm:space}.
When $f_S>R$, the error ball lies strictly outside the admissible cone; when $f_S\le-R$, the tolerance ball $B(w,\tau\nn w_2)$ of a single approximation $z\in S$ encloses the entire error ball.}\label{fig:cone}
\end{figure}

\subsection{An error budget for projecting the center}
For any candidate $z\in\HH$, the triangle inequality yields $\nn{y-z}_2/\nn y_2\le(\nn{C-z}_2+R)/(\nn C_2-R)$.
\Cref{fig:cone} illustrates the geometric criteria for $S$.
For the direct projection $z_S=P_SC$, a sufficient condition for~\cref{eq:goal} is
\begin{equation}\label{eq:budget}
 t_S\le b_\tau,\qquad b_\tau=\tau(\nn C_2-R)-R.
\end{equation}
If $b_\tau<0$, the ball radius $R$ must first be reduced before projection can certify~\cref{eq:goal}.
If $b_\tau\ge0$ and $S\subset S'$, orthogonality gives
\begin{equation}\label{eq:gain}
 t_{S'}^2=t_S^2-\nn{(P_{S'}-P_S)C}_2^2 ,
\end{equation}
so an enriched subspace must capture at least $\pos{t_S^2-b_\tau^2}$ in squared projection norm to satisfy~\cref{eq:budget}.
While~\cref{eq:yes} permits rescaling $P_SC$, condition~\cref{eq:budget} certifies the unscaled projection directly.

\section{Gradient projections and a common error decomposition}\label{sec:proj}

For a fixed trial space, we compare the nonlinear Petrov--Galerkin solution with the projection of the ball center.
Orthogonality separates the best approximation error from the additional error incurred by each method.

Let $V\subset H^{2s}(\TT^d)$ be a finite-dimensional real space of zero-mean functions with gradient space $S=\nabla V\subset\A$.
Consider the two discrete approximations
\begin{equation}\label{eq:paths}
 x_S=P_S\G(x_S),\qquad
 z_S=P_SC ,
\end{equation}
corresponding to a nonlinear fixed-point problem and a linear projection onto a fixed correction center, respectively, with the zero-frequency mean recovered from~\cref{eq:fixed}.
For any $z\in S$, orthogonality gives
\begin{equation}\label{eq:pyth}
 \nn{y-z}_2^2=\dist(y,S)^2+\nn{P_Sy-z}_2^2 .
\end{equation}

\subsection{The nonlinear Petrov--Galerkin discretization}
Let $u_V\in\RR\oplus V$ satisfy $x_S=\nabla u_V$.
For every $\phi\in V$, Parseval's identity yields
\[
 \pair{x_S-\G(x_S)}{\nabla\phi}
 =\pair{\FF(u_V)}{(\LL^*)^{-1}(-\Delta)\phi},
\]
which is well defined since $2-2s<2s$.
Thus the first equation in~\cref{eq:paths} is equivalent to a Petrov--Galerkin discretization of~\cref{eq:model} with trial and test spaces
\[
 \RR\oplus V,\qquad \RR\oplus(\LL^*)^{-1}(-\Delta)V .
\]
When $V$ is spanned by complete sine--cosine pairs, the multiplier preserves each frequency plane and the two spaces coincide.

\begin{proposition}[Existence and stability of the discrete solution]\label{prop:stable}
Let $A_S(z)=z-P_S\G(z)$ and $\kappa_S=\sup_{0\ne z\in S}\nn z_\infty/\nn z_2$.
For a given $a\in S$, set $\lambda=\Gamma\nn a_\infty$.
If there exists $h\ge0$ such that
\[
 \nn{A_S(a)}_2+\lambda h+\tfrac12\Gamma\kappa_Sh^2\le h,\qquad
 q_S=\lambda+\Gamma\kappa_Sh<1,
\]
then $S\cap B(a,h)$ contains a unique discrete solution $x_S$, and every $z\in S\cap B(a,h)$ satisfies
\[
 (1-q_S)\nn{z-x_S}_2\le\nn{A_S(z)}_2\le(1+q_S)\nn{z-x_S}_2 .
\]
\end{proposition}
\begin{proof}
Expanding $P_S\G(a+w)-a$ and applying $\nn{|w|^2}_2\le\kappa_S\nn w_2^2$ shows that $P_S\G$ maps $S\cap B(a,h)$ into itself.
Because $\Gamma\nn z_\infty\le q_S<1$ throughout the ball, $P_S\G$ contracts with factor at most $q_S$.
Applying the triangle and reverse triangle inequalities to $A_S(z)-A_S(x_S)$ yields the two-sided stability bound.
\end{proof}

\Needspace{6\baselineskip}
\subsection{Approximation bounds for the two projections}
\begin{theorem}[Quasi-optimality and center-projection bounds]\label{thm:quasi}
If $\delta_S=(q_*+\Gamma\nn{x_S}_\infty)/2<1$, then the nonlinear discrete solution satisfies
\begin{equation}\label{eq:quasi}
 \nn{y-x_S}_2^2\le\frac{\dist(y,S)^2}{1-\delta_S^2}.
\end{equation}
For any $y\in B(C,R)$ and any $\widetilde z\in S$ satisfying $\nn{\widetilde z-P_SC}_2\le\epsilon_P$,
\begin{equation}\label{eq:project}
 \nn{y-\widetilde z}_2^2\le\dist(y,S)^2+(R+\epsilon_P)^2 .
\end{equation}
\end{theorem}
\begin{proof}
Since $y=\G(y)$, the discrete equation gives $\nn{P_Sy-x_S}_2\le\nn{\G(y)-\G(x_S)}_2\le\delta_S\nn{y-x_S}_2$.
For the center projection, $\nn{P_Sy-\widetilde z}_2\le\nn{P_S(y-C)}_2+\epsilon_P\le R+\epsilon_P$.
Substituting these estimates into~\cref{eq:pyth} proves~\cref{eq:quasi,eq:project}.
\end{proof}

\subsection{Enrichment in batches and inexact nonlinear solves}
The interplay between space enrichment and inexact nonlinear solvers has been analyzed in~\cite{spGantner,spHeid}.
For a fixed center, \cref{eq:gain} directly quantifies the gain in squared projection norm.
For a nonlinear solve in an enriched space, the next proposition accounts for both enrichment and algebraic solver accuracy.

\begin{proposition}[Strict error reduction under inexact solves]\label{prop:decrease}
Assume that $x\in S\subset S'$ and $x'\in S'$ satisfy~\cref{eq:abs} with parameters $(g,\delta)$ and $(g',\delta')$, respectively.
For $G=\nn g_2>0$, define
\[
 r=\frac{\nn{P_{S'}g}_2}{G},\quad
 \beta=\pos{r\sqrt{1-\delta^2}-\delta\sqrt{1-r^2}},\qquad
 \zeta=\frac{(1+\delta)\nn{P_{S'}g'}_2}{G}.
\]
If $\beta>\delta'+\zeta$, then $\nn{y-x'}_2<\nn{y-x}_2$.
\end{proposition}
\begin{proof}
By~\cref{eq:abs}, the angle between $e=y-x$ and $g$ is at most $\arcsin\delta$, so projecting onto the direction of $P_{S'}g$ gives $\nn{P_{S'}e}_2\ge\beta\nn e_2$.
Updating inside $S'$ leaves the $S'^\perp$ error unchanged, while $\nn{P_{S'}(y-x')}_2\le\delta'\nn{y-x'}_2+\zeta\nn e_2$.
Setting $a=\nn{y-x'}_2/\nn e_2$, orthogonality yields $a^2\le1-\beta^2+(\delta'a+\zeta)^2$.
If $a\ge1$, dividing by $a^2$ contradicts $\beta>\delta'+\zeta$.
\end{proof}

\section{From individual Fourier modes to products of analytic neurons}\label{sec:spaces}

We show how a periodic ridge can represent many harmonics at once.
Cross terms in the quadratic Hamiltonian motivate products of ridges in different directions.

For $t=k\cdot\xi+\phi$ with $0\ne k\in\ZZ^d$, the harmonic $e^{\ii nt}$ is an eigenfunction of $(-\Delta)^s$ with eigenvalue $|k|^{2s}|n|^{2s}$.
If $f(\xi)=F(t)$, the periodic ridge ansatz $u(\xi)=U(t)$ therefore reduces~\cref{eq:model} to
\[
 U+\nu |k|^{2s}(-\partial_t^2)^s U+(b\cdot k)U'
   +\tfrac12|k|^2(U')^2=F(t).
\]
The single ridge $\sigma_r(t)$ defined below has gradient $-k\sum_{n\ge1}r^{n-1}\sin(nt)$.
For $0<r<1$, Parseval's identity gives a relative $L^2$ gradient error of $r^K$ upon truncation to the first $K$ harmonics.
When $u=U_i(t_i)+U_j(t_j)$ with $t_\ell=k_\ell\cdot\xi+\phi_\ell$, the quadratic Hamiltonian contains the cross term $(k_i\cdot k_j)U_i'(t_i)U_j'(t_j)$.
For oblique directions, the identity $L_r'=\ii F_r$ for the profiles in~\cref{eq:atoms} thus motivates the product neurons in~\cref{eq:pair}.

\subsection{Periodic profiles}
Approximation rates for ridge functions and cosine activations are established in~\cite{nnPetrushev,nnCosine}.
For $0\le r<1$, define the analytic periodic profiles
\begin{equation}\label{eq:atoms}
 \begin{aligned}
 L_r(t)&=-r^{-1}\log(1-re^{\ii t})
   =\sum_{n\ge1}\frac{r^{n-1}}n e^{\ii nt},\\
 F_r(t)&=\frac{e^{\ii t}}{1-re^{\ii t}}
   =\sum_{n\ge1}r^{n-1}e^{\ii nt},
 \end{aligned}
\end{equation}
taking the principal branch of the logarithm and setting $L_0=F_0=e^{\ii t}$ by continuity.
Then $L'_r=\ii F_r$, and the real part of $L_r$ together with its derivative satisfies
\[
 \sigma_r(t)=\operatorname{Re}L_r(t)=-\frac{\log(1-2r\cos t+r^2)}{2r},\qquad
 \sigma'_r(t)=\frac{-\sin t}{(1-r)^2+4r\sin^2(t/2)} .
\]

\begin{figure}[htbp]
\centering
\includegraphics[width=.97\linewidth]{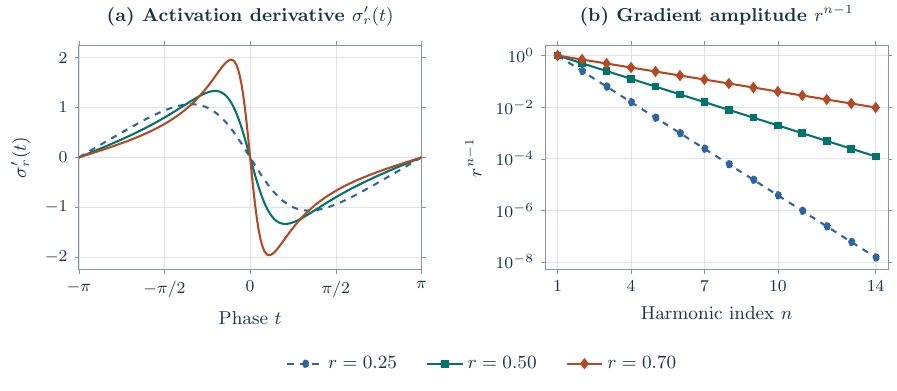}
\caption{Periodic activation derivative $\sigma_r'(t)$ and geometric harmonic decay $r^{n-1}$.
Increasing the shape parameter $r$ simultaneously sharpens the spatial gradient layer near $t=0$ and slows the decay of higher harmonics.}\label{fig:activation}
\end{figure}

\Needspace{4\baselineskip}
In the phase variable $t=k\cdot\xi+\phi$, the wavevector $k$ fixes the normal direction and $\phi$ sets the shift.
As $r\uparrow1$, the gradient concentrates near $t=0\bmod 2\pi$ on the normal scale $(1-r)/(\sqrt r\,|k|)$, while the harmonic gradient amplitudes decay geometrically as $r^{n-1}$ (\cref{fig:activation}).

Given a dictionary $\mathcal D$ of complex-valued functions, define the real trial space
\[
 V(\mathcal D)=\left\{2\operatorname{Re}\sum_{\psi\in\mathcal D}
       a_\psi\psi:\ a_\psi\in\mathbb C\right\}.
\]
Taking $\mathcal D=\{F_0(k\cdot\xi):k\in\Lambda\}$, where $\Lambda$ contains one representative of each conjugate pair, recovers the sparse Fourier space $V^F_\Lambda$.
For a neural trial space $V^{NN}$, the hidden parameters are fixed and the output coefficients are determined from~\cref{eq:paths}, with each complex column contributing two real coefficients.
Retaining independent Fourier coefficients along selected directions produces a hybrid linear--ridge space~\cite{nnRidge}.

\subsection{Coupling between phases}
Let $k_1,\ldots,k_m\in\ZZ^d$ be linearly independent integer directions and set $t_i=k_i\cdot\xi+\phi_i$.
Univariate variations are represented by $L_{r_i}(t_i)$ and $F_p(t_i)$.
To capture the sum and difference frequencies produced by the quadratic nonlinearity, we introduce bivariate product neurons
\begin{equation}\label{eq:pair}
 F_p(t_i)F_q(\sigma t_j)
  =\sum_{n,l\ge1}p^{n-1}q^{l-1}e^{\ii(nt_i+\sigma lt_j)},
 \qquad \sigma=\pm1 .
\end{equation}
Several radius pairs $(p,q)$ are allowed on each sign branch to resolve the coefficient modulation induced by $\K$.
Pairing a univariate profile with a bivariate product yields trivariate products $F_p(t_i)F_q(\sigma t_j)F_r(\rho t_\ell)$ with $\rho=\pm1$.
Ordering direction indices in decreasing order and fixing the leading sign to $+1$ ensures that distinct direction subsets or sign branches have disjoint Fourier supports even after conjugation.
Consequently, the resulting gradient subspaces form mutually orthogonal blocks.

\subsection{Fourier pair counts and the width of ridge approximations}
Ordering conjugate frequency pairs by decreasing gradient energy $2|\widehat C_k|^2$, let $c_K^2$ and $t_K^2$ denote the energy in the first $K$ pairs and in the tail, respectively, and set $f_K=s_\tau t_K-\tau c_K$.
The minimum number $K_{\mathrm{opt}}$ of Fourier pairs needed to satisfy~\cref{eq:goal} obeys
\begin{equation}\label{eq:K}
 \min\{K:f_K\le R\}\le K_{\mathrm{opt}}\le\min\{K:f_K\le-R\},
 \qquad \min\varnothing=+\infty .
\end{equation}
Indeed, the leading $K$ pairs minimize $f_S$ over all $K$-pair Fourier spaces, so \cref{thm:space} yields both bounds.
Grouping collinear frequencies and sorting lines by total energy similarly produces a lower bound on the width of any single-direction periodic ridge approximation.

\begin{theorem}[Separation between ridge and Fourier representations]\label{thm:width}
Let $1\le m\le d$, $A\ne0$, $0<r<1$, $w=A\sum_{j=1}^m\sigma_r(\xi_j)$, and $x=\nabla w$.
Assume that $\nn{y-x}_2\le\varepsilon\nn x_2$, $\varepsilon\le\tau/(1+\tau)$, $\alpha=\arcsin\tau+\arcsin\varepsilon<\pi/2$, and $\chi=\sin\alpha<1/\sqrt m$.
Then the minimum number of periodic ridge functions needed to achieve~\cref{eq:goal} is $m$.
Moreover, any trigonometric polynomial achieving~\cref{eq:goal} with $K=mJ+l$ nonzero frequency pairs ($0\le l<m$) satisfies
\begin{equation}\label{eq:separate}
 r^J\sqrt{1-l(1-r^2)/m}\le\chi,\qquad
 K\ge m\,\frac{\log(1/\chi)}{\log(1/r)} .
\end{equation}
\end{theorem}
\begin{proof}
Since $\nn y_2\ge(1-\varepsilon)\nn x_2$, $w$ meets~\cref{eq:goal}.
Conversely, if a subspace $S$ contains an admissible gradient, applying~\cref{eq:no} on $B(x,\varepsilon\nn x_2)$ with $\sin\theta=\dist(x,S)/\nn x_2$ ($0\le\theta\le\pi/2$) yields $\sin(\theta-\arcsin\tau)\le\varepsilon$, hence $\sin\theta\le\chi$.
Because the nonzero frequencies of each periodic ridge function are collinear, fewer than $m$ ridge functions omit at least one coordinate axis, giving $\sin\theta\ge1/\sqrt m>\chi$, a contradiction.

On each axis, the $n$th harmonic contributes $A^2r^{2(n-1)}/2$ to the gradient energy.
Retaining the largest $K=mJ+l$ pairs leaves relative tail energy $r^{2J}(1-l(1-r^2)/m)$, and the weighted arithmetic--geometric mean inequality yields $1-l(1-r^2)/m\ge r^{2l/m}$, establishing~\cref{eq:separate}.
\end{proof}

This separation is realized by finite trigonometric loads: let $w_H$ truncate $w$ after $H$ harmonics per axis and set $f=\LL w_H$.
Whenever $2\Gamma\nn{\nabla w_H}_{\A}<1$, \cref{eq:q0} implies $\nn{y-\nabla w_H}_2\le q_0\nn y_2/2$, permitting the choice
\[
 \varepsilon=r^H+\frac{q_0}{2-q_0}\sqrt{1-r^{2H}} .
\]
For any fixed $\tau<1/\sqrt m$, choosing $H$ sufficiently large and then $|A|$ sufficiently small fulfills the hypotheses of \cref{thm:width}.
Whereas this lower bound governs additive single-direction ridge sums, the bivariate and trivariate products~\cref{eq:pair} span multiple frequency rays simultaneously and thereby compress cross-directional interactions as well.

\section{Two preconditioned corrections and fast assembly}\label{sec:alg}

We construct the error ball in two steps and bound the quadratic remainder.
We then identify the profiles and assemble their gradient Gram matrix in closed form.

\subsection{Truncated corrections and the quadratic remainder}
Assume that the load frequencies lie along $m$ linearly independent integer directions.
Let $\mathcal T_\epsilon$ order frequency pairs by decreasing gradient energy and retain the shortest prefix whose discarded tail has $L^2$ norm below $\epsilon$, and let $P_1$ denote the orthogonal projection onto sums of univariate gradients along the $m$ directions.
With $D_0=\tau\nn{x_0}_2$, the first correction is
\begin{equation}\label{eq:first}
 \begin{aligned}
 v_0 &= \mathcal T_{2D_0}x_0, &
 a &= \mathcal T_{0.24D_0}P_1\G(v_0),\\
 h &= \mathcal T_{\lambda D_0}\Pi_{1600}(I-P_1)\G(v_0), &
 w &= a+h ,
 \end{aligned}
\end{equation}
where $\Pi_{1600}$ keeps at most $1{,}600$ leading frequency pairs and $h$ consists solely of two-direction interactions.
In the second correction, the full load is restored and the residual is evaluated at $w$:
\begin{equation}\label{eq:second}
 \widetilde g=\G(a)-\K(a\cdot h)-w,\qquad
 g=\G(w)-w=\widetilde g-\tfrac12\K(|h|^2).
\end{equation}
The cross term $a\cdot h$ spans at most three directions.
Because the residual is evaluated at the retained state $w$, the truncation in~\cref{eq:first} shifts only the base point, while the omitted mixed square $-\tfrac12\K(|h|^2)$ is controlled explicitly by the following lemma.

\begin{lemma}[Second-moment bound for the mixed quadratic remainder]\label{lem:square}
Writing $\widehat h_k=\ii d_k n_k$ ($n_k=k/|k|$) on one side of each conjugate pair, define
\[
 M=\int hh^\top\dd\mu=2\sum_{k>0}|d_k|^2n_kn_k^\top,\qquad
 T=2\sum_{k>0}|d_k|\sqrt{n_k^\top M n_k},\qquad D=\nn h_2.
\]
Then the omitted quadratic remainder satisfies
\begin{equation}\label{eq:moment}
 \nn{g-\widetilde g}_2\le E:=\tfrac{\Gamma}{2}\sqrt{T^2-D^4},
 \qquad
 \nn{g-\widetilde g}_{\A}\le E_{\A}:=\tfrac{\Gamma}{2}(\nn h_{\A}^2-D^2).
\end{equation}
\end{lemma}
\begin{proof}
Expanding the first factor of $h\cdot h$ in a Fourier series and using the $L^2$-invariance of modulation yields $\nn{|h|^2}_2\le2\sum_{k>0}|d_k|\nn{n_k\cdot h}_2=T$.
Because the zero-frequency mode $D^2$ of $|h|^2$ is annihilated by $\K$, Parseval's identity and the Wiener product inequality give the two bounds in~\cref{eq:moment}.
\end{proof}

When $h$ contains $N_h$ positive frequencies, evaluating~\cref{eq:moment} in coordinates on $\operatorname{span}\{k_1,\ldots,k_m\}$ takes $O(m^2N_h)$ operations.
To assemble the enclosure~\cref{eq:ballapprox} under~\cref{eq:q0}, assume $\delta_{\A}=(q_0+\Gamma\nn w_{\A})/2<1$ and choose an upper bound $U\ge\Gamma\nn w_\infty$.
Estimating~\cref{eq:defect} in $\A$ yields
\begin{equation}\label{eq:delta}
 \begin{aligned}
 \nn{y-w}_{\A}&\le L:=(\nn{\widetilde g}_{\A}+E_{\A})/(1-\delta_{\A}),\\
 \delta&=\min\{\delta_{\A},(U+\min\{q_0,U+\Gamma L\})/2\},
 \end{aligned}
\end{equation}
where the second line uses $\Gamma\nn y_\infty\le\min\{q_0,U+\Gamma L\}$.
To compute $U$, each univariate component $a_j$ along the unit direction $n_{k_j}$ is sampled at $384$ equispaced points with spacing $\Delta t$, and its range is widened on both ends by the linear interpolation remainder $(\Delta t)^2\nn{a_j''}_{\A}/8$ (bounding $\nn{a_j''}_\infty$ by $\nn{a_j''}_{\A}$).
Maximizing the combined gradient norm over the vertices of this box, adding $\nn h_{\A}$, and scaling by $\Gamma$ produces a certified bound $U$.

\subsection{Identification of directions and profiles}
For a linear response $x_0(\xi)=\sum_i n_{k_i}H_i(k_i\cdot\xi)$, if coordinate $l$ is nonzero only in $k_i$, then
\[
 x_0(\xi+\alpha e_l)-x_0(\xi)\ \in\ \operatorname{span}\{k_i\}.
\]
Candidate integer directions are identified from parallel nonzero differences at two anchor points, scaled by a periodicity check, and aligned with the input lattice.
Choosing dual vectors $v_j$ satisfying $k_i\cdot v_j=\delta_{ij}$, each profile along the common slice $\xi=t\sum_j v_j$ satisfies $H_i(t)=|k_i|\,v_i\cdot x_0(\xi)$.
Setting $\gamma_{i,n}=-\ii\widehat H_i(n)$, whenever $\gamma_{i,1}\ne0$ we extract
\begin{equation}\label{eq:fit}
 \phi_i=\arg\gamma_{i,1},\qquad
 r_i=\frac{\operatorname{Re}(\gamma_{i,2}e^{-2\ii\phi_i})}{|\gamma_{i,1}|}.
\end{equation}
For $\gamma_{i,n}=A_i r_i^{n-1}e^{\ii n\phi_i}$ with $A_i>0$, \cref{eq:fit} recovers the parameters exactly once the fundamental frequency is known and the first two moments are unaliased.

The slice is initially sampled at $48$ points and refined to $240$ points if needed; whenever the translation test is inconclusive, a matrix pencil built from the gradient Jacobians at two anchor points identifies the directions.
The extracted parameters are used solely to initialize the candidate basis (with radii restricted to $(0.1,0.9]$), while final accuracy is certified independently by~\cref{eq:budget}.

\subsection{Closed-form gradient inner products}
Exploiting separable product structure can dramatically accelerate neural integration~\cite{nnTensor}.
Here, gradient inner products within each sign block admit closed-form formulas.
For $\Psi_p=\prod_{j\in I}F_{p_j}(\sigma_jt_j)$ and $z_j=p_jq_j$, define
\[
 M_0(z)=\frac1{1-z},\qquad M_1(z)=\frac1{(1-z)^2},\qquad
 M_2(z)=\frac{1+z}{(1-z)^3}.
\]
Because $M_l(z)=\sum_{n\ge1}n^lz^{n-1}$ and frequencies in the lattice have unique integer coordinates,
\begin{equation}\label{eq:gram}
 \int\nabla\Psi_p\cdot\overline{\nabla\Psi_q}\,\dd\mu
 =\sum_{i,j\in I}\sigma_i\sigma_j(k_i\cdot k_j)
 \prod_{\ell\in I}M_{\mathbf1_{\ell=i}+\mathbf1_{\ell=j}}(z_\ell).
\end{equation}
In a univariate block, each factor of type $L$ reduces the moment order by one.
Inner products with the finitely supported center $C$ are summed solely over its active Fourier support.
When $r=0$, only a single column is kept in that direction since $L_0=F_0$; nearly dependent univariate and bivariate columns are pruned at a relative pivot threshold of $10^{-11}$.

For the retained linearly independent columns, the one-sided Gram matrix $A$ in~\cref{eq:gram} is real, symmetric, and positive definite.
Let $A=BB^\top$ be its lower-triangular Cholesky factorization and set $b_j=\int C\cdot\overline{\nabla\Psi_j}\,\dd\mu$.
The block projection energy equals $2\nn{B^{-1}b}_2^2$, and the same factorization immediately yields the projected energy $E_j$ for every prefix of length $j$.
The next enrichment block and prefix length are chosen by maximizing the average gain per added column, $\max_{l>j}(E_l-E_j)/(l-j)$.

\subsection{Adaptive solution procedure}
All three methods---nonlinear Fourier--Galerkin ($\fstar$), two-step Fourier projection ($\ftwo$), and two-step coupled neural projection ($\ntwo$)---operate on nonzero frequencies in the lattice $\sum_i\ZZ k_i$.
In $\fstar$, each step selects the shortest frequency prefix whose residual tail norm is at most $T_g$, augments the support, and re-solves the first equation of~\cref{eq:paths}.
We set $T_g=0.55\tau\nn{x_0}_2$ on the first batch and subsequently
\[
 T_g=\min\bigl\{0.99G,\ \max\{0.9(1-\delta)\tau\nn x_2/(1+\tau),\
                                  \Gamma\nn x_2G\}\bigr\},
\]
accepting the iterate when $\delta=(q_0+\Gamma\nn x_{\A})/2<1$ and $G/(1-\delta)\le\tau\nn x_2/(1+\tau)$.
\Cref{alg:two} summarizes the shared two-step correction and projection procedure for $\ftwo$ and $\ntwo$.

\begin{algorithm}[htbp]
\caption{Two-step preconditioned correction and projection for given $f,b,\nu,s,\tau$}\label{alg:two}
\begin{enumerate}[label=\arabic*.,ref=\arabic*,leftmargin=1.8em,itemsep=2pt,topsep=3pt]
\item Compute $x_0=\K f$ and verify the contraction hypothesis in~\cref{eq:q0}.
For $\ntwo$, extract the initial profile parameters from~\cref{eq:fit}.
\item Form $w$ and $\widetilde g$ via~\cref{eq:first,eq:second}, and compute $(C,R)$ and $b_\tau$ from~\cref{eq:moment,eq:delta,eq:ballapprox,eq:budget}.
Specifically, obtain $C$ by dropping frequencies with amplitudes below $10^{-12}\nn{C_0}_2$ from $C_0=w+\widetilde g/(1-\delta^2)$ and set $\epsilon=\nn{C-C_0}_2$.
If $b_\tau<0$, go to \cref{step:fallback}.
\item For $\ftwo$, select leading frequencies of $C$ in decreasing order of energy.
For $\ntwo$, initialize each direction with $L_{r_i},F_{r_i}$ and greedily add univariate and product columns using~\cref{eq:gram}.
Compute $z_S=P_SC$; once~\cref{eq:budget} holds, recover the mean via~\cref{eq:fixed} and return the certified approximation.
\item\label[algstep]{step:fallback} For $\ntwo$, if $b_\tau>0$, the full candidate set exceeds the budget, and the squared univariate projection loss exceeds $b_\tau^2/2$, release independent univariate Fourier modes until the univariate squared loss is at most $0.11b_\tau^2$, then select product columns.
If needed, evaluate the full quadratic term and re-project, or switch to $\fstar$.
Return an approximation only when its certified relative gradient error bound is at most $\tau$.
\end{enumerate}
\end{algorithm}
\FloatBarrier

\section{Numerical experiments}\label{sec:tests}

We test both unweighted and gradient-weighted marking and use independent reference balls to verify the gradient tolerance.
We then compare representation sizes at a common tolerance and total costs at matched gradient accuracy in dimensions up to $128$.

\subsection{Test problems and error measures}
We set $d=4m$, $\nu=0.035$, and draw drift entries $b_l\sim U[-0.08,0.08]$.
Each integer direction $k_j$ has three private coordinates with entries drawn uniformly from $\pm2,\ldots,\pm5$, a common entry $c$ in $m$ shared coordinates, and zeros elsewhere; after a common coordinate permutation, $k_i\cdot k_j=mc^2$ for all $i\ne j$.
The load has zero mean and nonzero positive-frequency coefficients prescribed through its linear response:
\begin{equation}\label{eq:load}
 \frac{n|k_j|\,\widehat f_{nk_j}}{\ell_{nk_j}}
 =\alpha A_jr_j^{n-1}e^{\ii(n\phi_j+\omega_{jn})},
 \qquad 1\le n\le H ,
\end{equation}
with $A_j\sim U[0.7,1.3]$, $\phi_j\sim U[-\pi,\pi]$, and $\alpha>0$ chosen to match the target nonlinearity level $\mu_0=\Gamma\nn{x_0}_{\A}$.
Unless stated otherwise, $\omega_{jn}=0$ and $r_j$ is drawn uniformly from the interval in \cref{tab:input}.
Thus the linear response is specified while the exact nonlinear solution remains unknown.

\begin{table}[htbp]
\centering\small
\caption{Parameters of the oblique-direction benchmark families.
Each family consists of $12$ problems ($4$ of which are independent test instances generated after fixing algorithmic parameters); $\lambda$ sets the mixed-component truncation in~\cref{eq:first}.}\label{tab:input}
\begin{tabular}{@{}crrcccrcc@{}}
\toprule
Family & $d$ & $m$ & $c$ & $s$ & $\mu_0$ & $H$ & $r_j$ & $\lambda$\\
\midrule
B &16&4&2&0.73&0.26&14&$[0.34,0.61]$&1.40\\
G &16&4&2&0.73&0.26&64&$[0.76,0.83]$&1.90\\
C &24&6&3&0.78&0.34&14&$[0.34,0.61]$&0.75\\
\bottomrule
\end{tabular}
\end{table}

\Needspace{7\baselineskip}
For independent offline assessment, a separate high-resolution solve on an enlarged support with the full quadratic residual constructs a reference ball $B(C_{\mathrm{r}},R_{\mathrm{r}})$ via~\cref{eq:ball}.
Writing $D(z)=\nn{z-C_{\mathrm{r}}}_2$, the true relative gradient error $e(z)$ of any approximation $z$ satisfies
\begin{equation}\label{eq:ref}
 \frac{\pos{D(z)-R_{\mathrm{r}}}}{\nn{C_{\mathrm{r}}}_2+R_{\mathrm{r}}}
 \le e(z):=\frac{\nn{z-y}_2}{\nn y_2}
 \le\frac{D(z)+R_{\mathrm{r}}}{\nn{C_{\mathrm{r}}}_2-R_{\mathrm{r}}} .
\end{equation}
All analytic column norms include full infinite harmonic tails.
All computations are performed in IEEE double precision, and the reference ball is used solely for offline error assessment.

\subsection{Experiment 1. Residual marking and gradient-weighted marking}\label{sec:mark}
To test the single-step ranking effect illustrated by~\cref{eq:twomode}, we compare the unweighted residual indicator $p_k^{\mathrm{R}}=|\widehat{\FF(v)}_k|^2$ against the gradient-weighted indicator $p_k^{\mathrm{G}}=\eta_k^2$.
Alongside families B and C, we include an orthogonal family with $(m,c,s,\mu_0)=(2,0,0.68,0.16)$ (using the $H,r_j$ of family B) and two variants of family B: one with randomized higher-harmonic phases $\omega_{jn}\sim U[-\pi,\pi]$ ($n\ge2$) and one with fundamental forcing ($H=1$).
Four problems per family are tested at tolerances $\tau\in\{2\%,0.5\%,0.1\%\}$.

Starting from the constant space, each step along the Fourier trajectory selects the shortest prefix ordered by decreasing $p_k^{\mathrm{G}}$ capturing at least fraction $\theta$ of the squared gradient residual, where
\[
 \theta=\min\bigl\{0.97,\max\{0.75,1-(0.55\tau\nn x_2/G)^2\}\bigr\}.
\]
At each step, both rules are compared from the same current iterate with the same number of added pairs, yielding Galerkin updates $x_{\mathrm{R}}$ and $x_{\mathrm{G}}$.
For $\Delta=\nn{y-x_{\mathrm{R}}}_2^2-\nn{y-x_{\mathrm{G}}}_2^2$, the shared reference ball certifies
\[
 \big|\Delta-D(x_{\mathrm{R}})^2+D(x_{\mathrm{G}})^2\big|
 \le 2R_{\mathrm{r}}\nn{x_{\mathrm{R}}-x_{\mathrm{G}}}_2 .
\]
Pooling the three tolerance trajectories and removing duplicate (equation, iterate, candidate-support) states yields $118$ distinct comparisons, $55$ of which choose identical supports.
Among the $63$ steps with differing supports, gradient-weighted marking achieves a strictly smaller gradient error in $55$ cases ($87.3\%$), unweighted marking wins in only $1$ case, and the interval for $\Delta$ contains zero in $7$ cases, confirming the advantage of preconditioned gradient marking.

\subsection{Experiment 2. Verification of the gradient tolerance}\label{sec:cert}
In \cref{sec:cert,sec:size,sec:cost}, all $36$ problems in \cref{tab:input} are solved at $\tau=10^{-3}$, with Fourier support caps of $1{,}800$ pairs online and $4{,}800$ pairs for reference solves.
In the neural trial space, each direction starts from $L_{r_i},F_{r_i}$ and appends $F$ columns with radii $0.46,0.80,1.075,0.15$ times $r_i$ in that order, retaining only columns with radius at most $0.965$.
Each bivariate sign branch uses the ordered scaling pairs $(p/r_i,q/r_j)$ given by
\[
 \begin{gathered}
 (0.72,0.72),\ (0.28,0.28),\ (0.96,0.96),\ (0.50,0.90),\ (0.90,0.50),\\
 (0.18,0.77),\ (0.77,0.18),\ (0.82,0.99),\ (0.99,0.82),\ (0.085,0.085),
 \end{gathered}
\]
and each trivariate sign branch scales all three radii uniformly by $0.74$ or $0.32$.

\begin{table}[htbp]
\centering\small
\caption{A posteriori gradient error certification for the neural projection $\ntwo$ at $\tau=10^{-3}$.
The first two numerical columns report the mean and maximum relative ball radius; the last two report the number of certified problems and the largest reference upper bound in~\cref{eq:ref} (maxima rounded upward).}\label{tab:cert}
\begin{tabular}{@{}ccccc@{}}
\toprule
Family & Mean $R/\nn C_2$ & Max.\ $R/\nn C_2$ & Certified & Max.\ error bound\\
\midrule
B & $0.0222\%$ & $0.0281\%$ & $12/12$ & $0.0784\%$\\
G & $0.0215\%$ & $0.0245\%$ & $12/12$ & $0.0781\%$\\
C & $0.0393\%$ & $0.0508\%$ & $12/12$ & $0.0672\%$\\
\bottomrule
\end{tabular}
\end{table}

As summarized in \cref{tab:cert}, $\ntwo$ passes the a posteriori certification on all $36$ problems purely within the analytic neural space, without invoking fallback Fourier modes.
Every certified approximation is independently confirmed by the reference ball to have relative gradient error at most $0.0784\%$ (well below $0.1\%$).
An independent evaluation of $\K(|h|^2)/2$ gives a remainder norm of at most $0.260 E$ on these problems, where $E$ is the bound in~\cref{eq:moment}.
Trivariate products are activated only in the six-direction family C, where $243$ complex trivariate columns are selected across the $12$ problems.

\subsection{Experiment 3. Representation size for a common center}\label{sec:size}
At $\tau=10^{-3}$, $\ftwo$ and $\ntwo$ share the exact same correction center $C$ and radius $R$.
With $J$ additional univariate and bivariate complex columns and $J_3$ trivariate complex columns, $\ntwo$ uses $4m+2J+2J_3$ real output coefficients, compared with $2$ real coefficients per nonzero frequency pair for Fourier spaces.
Storage counts include the mean, wavevector directions, indices, profile parameters, and coefficients.

\begin{figure}[htbp]
\centering
\includegraphics[width=.99\linewidth]{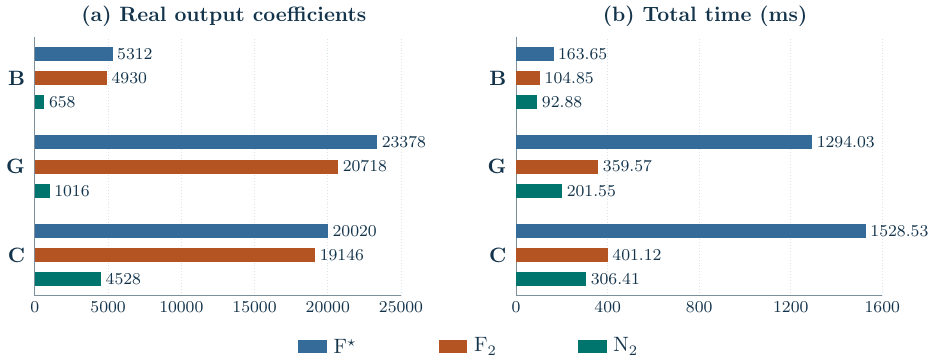}
\caption{Outer real coefficient counts and total runtimes at common tolerance $\tau=10^{-3}$.
Each bar aggregates $12$ problems, including value and gradient evaluation at $32{,}768$ points per problem (timing protocol in \cref{sec:cost}).}\label{fig:cost}
\end{figure}

\Cref{fig:cost} displays the coefficient counts and runtimes across all three families.
In total, $\fstar$, $\ftwo$, and $\ntwo$ retain $48{,}710$, $44{,}794$, and $6{,}202$ real output coefficients, respectively---an $86.2\%$ reduction for $\ntwo$ relative to $\ftwo$ and an $87.3\%$ reduction relative to $\fstar$.
The corresponding output storage drops from $872{,}784$ bytes ($\fstar$) and $806{,}632$ bytes ($\ftwo$) to $182{,}080$ bytes ($\ntwo$, a $4.4\times$ compression), while the underlying correction centers span $3{,}040$ to $66{,}676$ frequency pairs per problem.

\Needspace{9\baselineskip}
\subsection{Experiment 4. Total cost at matched gradient accuracy}\label{sec:cost}
To compare costs at matched gradient errors, we fix the neural output $z_{\mathrm{N}}$ on each problem and test up to $12$ tolerances offline for each Fourier method.
Writing $D_i=D(z_i)$ for $i\in\{\mathrm{N},\mathrm{F}\}$, a pair is declared matched whenever $D_{\mathrm{F}}>R_{\mathrm{r}}$ and
\begin{equation}\label{eq:match}
 \left[\frac{\pos{D_{\mathrm{N}}-R_{\mathrm{r}}}}{D_{\mathrm{F}}+R_{\mathrm{r}}},
       \frac{D_{\mathrm{N}}+R_{\mathrm{r}}}{D_{\mathrm{F}}-R_{\mathrm{r}}}\right]
 \subseteq [1/1.05,1.05],
\end{equation}
which bounds the ratio of the larger to the smaller relative gradient error by $1.05$.
Adjusting the tolerance of $\ftwo$ also scales its truncation budget in~\cref{eq:first}, allowing $\ftwo$ to construct its own matched-accuracy center.

All runs execute sequentially on a single CPU thread of the same compute node.
Three interleaved trials are performed per problem, retaining the complete timing record of the median-time run.
Timings capture the entire online workflow---direction and profile identification, basis construction, assembly, solve, a posteriori verification, and value/gradient evaluation at $32{,}768$ common query points---excluding offline problem setup and reference verification.

\begin{table}[htbp]
\centering\small
\caption{Representation size and total runtime at matched gradient accuracy~\cref{eq:match}.
Each method pair is summed over its matched subset; total time includes $32{,}768$-point value and gradient evaluation, and the final column reports the total-time ratio relative to the corresponding Fourier baseline.}\label{tab:matched}
\begin{tabular}{@{}ccrrrr@{}}
\toprule
Matched & Method & Real coefficients & Output (ms) & Total (ms) & Time ratio\\
\midrule
$34/36$ & $\fstar$ & 43,020 & 647.11 & 2,537.04 & 1.000\\
        & $\ntwo$  & 5,616  & 320.28 & 563.85   & 0.222\\
\midrule
$35/36$ & $\ftwo$  & 43,668 & 643.53 & 837.06   & 1.000\\
        & $\ntwo$  & 5,680  & 326.30 & 572.31   & 0.684\\
\bottomrule
\end{tabular}
\end{table}

\Cref{tab:matched} demonstrates substantial simultaneous savings in both representation size and wall-clock time.
Relative to nonlinear Fourier--Galerkin ($\fstar$) on the $34$ matched problems, $\ntwo$ reduces outer real coefficients by $86.9\%$ ($5{,}616$ vs.\ $43{,}020$), halves output evaluation time ($320.28$ vs.\ $647.11$~ms), and cuts total runtime by $77.8\%$ ($563.85$ vs.\ $2{,}537.04$~ms, a $4.5\times$ speedup).
Relative to the two-step Fourier projection ($\ftwo$) on the $35$ matched problems, $\ntwo$ uses $87.0\%$ fewer real coefficients ($5{,}680$ vs.\ $43{,}668$) and lowers total runtime by $31.6\%$ ($572.31$ vs.\ $837.06$~ms).
Relative to $\ftwo$, $\ntwo$ saves $317.23$~ms in value and gradient evaluation, more than offsetting the additional $52.48$~ms spent before evaluation.
All three methods meet the prescribed tolerance on all $36$ problems.
Discrete changes in mode count leave two problems unmatched for $\fstar$ and one for $\ftwo$.
On the $11$ of $12$ held-out problems matched with $\ftwo$, $\ntwo$ reduces total time from $263.86$ to $181.98$~ms ($31.0\%$).

\subsection{Experiment 5. Growth in the number of independent directions}\label{sec:dim}
To study scaling with dimension and direction count, we take $d=4m\in\{16,32,64,128\}$ with the family B parameters in~\cref{eq:load} and $\mu_0=0.16$.
Denoting the $i$th row of $K$ by $k_i^\top$, each direction retains three private coordinates, while before permutation the final $m$ columns of $K$ take the two structured forms
\[
 K_{\mathrm{I}}^{\mathrm{tail}}=\mathbf1\mathbf1^\top,\qquad
 K_{\mathrm{II}}^{\mathrm{tail}}=[\,2\mathbf1,e_1,\ldots,e_{m-1}\,],
 \qquad \mathbf1\in\RR^m .
\]
Hence $k_i\cdot k_j=a$ for $i\ne j$, with growing coupling $a=m$ in family I and fixed coupling $a=4$ in family II.
At each dimension, both families share $4$ independent random instances.
Online Fourier and reference supports are capped at $12{,}000$ and $21{,}000$ pairs, respectively, while the mixed term retains up to $1{,}600$ pairs.

\paragraph{Fast box-maximum bound}
When $a>0$ and $KK^\top=\operatorname{diag}(\gamma_i)+a\mathbf1\mathbf1^\top$, evaluating the box maximum in~\cref{eq:delta} requires inspecting at most $m+1$ vertices rather than $2^m$.
Indeed, letting $q_i\in[l_i,h_i]$ denote the coefficient along $k_i$, Legendre duality gives
\[
 \max_q |K^\top q|^2=\max_{t\in\RR}
 \left\{\sum_i\max_{q_i\in\{l_i,h_i\}}(\gamma_iq_i^2+2atq_i)-at^2\right\}.
\]
Since $\gamma_i\ge0$, each optimal endpoint switches once at $2at=-\gamma_i(l_i+h_i)$, so sorting the $m$ thresholds identifies all candidate vertices in $O(m\log m)$ time.

\paragraph{Verification of intrinsic direction count}
Let $M_{\mathrm{r}}=\int C_{\mathrm{r}} C_{\mathrm{r}}^\top\dd\mu$ with eigenvalues ordered decreasingly.
For any field $z$ whose range lies in a fixed subspace $E\subset\RR^d$ of dimension less than $m$ (with orthogonal projection $\Pi_E$), orthogonality and the min--max principle give
\[
 \nn{C_{\mathrm{r}}-z}_2^2\ge\operatorname{tr}\bigl((I-\Pi_E)M_{\mathrm{r}}\bigr)
 \ge\sum_{j\ge m}\lambda_j(M_{\mathrm{r}}).
\]
By~\cref{eq:ref},
\begin{equation}\label{eq:missing}
 e(z)\ge \frac{\pos{\sqrt{\lambda_m(M_{\mathrm{r}})}-R_{\mathrm{r}}}}
                      {\nn{C_{\mathrm{r}}}_2+R_{\mathrm{r}}} .
\end{equation}
On all $32$ problems, the right-hand side of~\cref{eq:missing} exceeds $7.36\%$, proving that any approximation achieving $0.1\%$ relative gradient error must span at least $m$ independent directions.
We also track the gradient energy effective rank $r_E=(\operatorname{tr}M_{\mathrm{r}})^2/\operatorname{tr}(M_{\mathrm{r}}^2)$.

\begin{table}[htbp]
\centering\small
\caption{High-dimensional scaling from $d=16$ to $d=128$ ($m=d/4$ independent directions).
Each row sums over $4$ problems; both Fourier methods satisfy the matched-accuracy criterion~\cref{eq:match} with $\ntwo$ on every problem, and timings include $32{,}768$-point evaluation per problem.}\label{tab:dim}
\begin{tabular}{@{}crrrrrrrr@{}}
\toprule
 & & & \multicolumn{3}{c}{Real output coefficients} & \multicolumn{3}{c}{Total time (ms)}\\
\cmidrule(lr){4-6}\cmidrule(l){7-9}
Family & $d$ & $m$ & $\fstar$ & $\ftwo$ & $\ntwo$ & $\fstar$ & $\ftwo$ & $\ntwo$\\
\midrule
I &16 &4  &536&536&126&26.46&21.71&26.48\\
  &32 &8  &2,050&2,048&456&92.62&70.14&68.94\\
  &64 &16 &9,730&9,760&1,812&551.77&307.14&284.49\\
  &128&32 &41,562&41,498&7,572&5,218.44&1,169.82&1,157.63\\
\midrule
II&16 &4  &536&536&126&24.55&19.45&24.11\\
  &32 &8  &1,038&1,040&264&53.40&44.74&52.06\\
  &64 &16 &1,544&1,538&326&107.39&96.15&122.84\\
  &128&32 &2,806&2,808&512&252.66&287.42&411.72\\
\bottomrule
\end{tabular}
\end{table}

At $\tau=10^{-3}$, all three methods pass a posteriori certification on all $32$ problems, with largest reference error bounds in~\cref{eq:ref} equal to $0.0772\%$ ($\fstar$), $0.0972\%$ ($\ftwo$), and $0.0965\%$ ($\ntwo$, rounded upward); $\ntwo$ succeeds purely with analytic columns in every instance.

\begin{figure}[htbp]
\centering
\includegraphics[width=.98\linewidth]{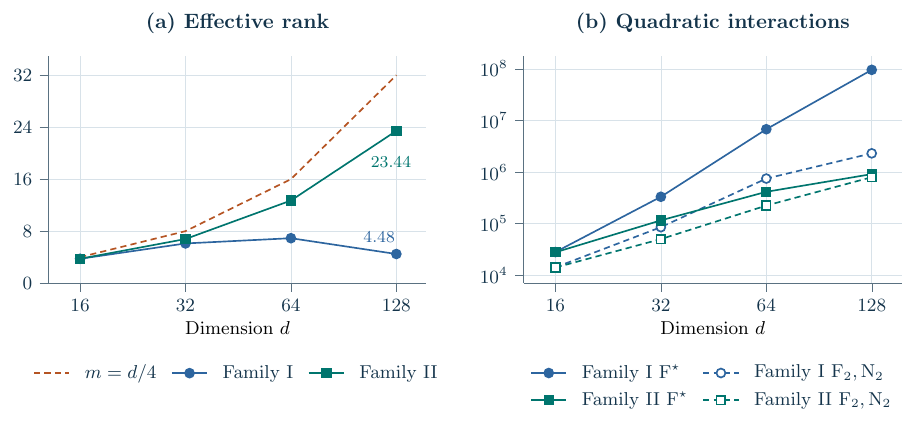}
\caption{Effective rank and nonlinear pairing growth from $d=16$ to $d=128$.
Panel~(a) plots the median effective rank $r_E$ across $4$ problems per dimension; panel~(b) plots total nonzero quadratic interactions (counting sum and difference contributions separately) at $\tau=10^{-3}$, where $\ftwo$ and $\ntwo$ share identical corrections.}\label{fig:dim}
\end{figure}

\Cref{fig:dim}(a) illustrates the contrasting directional geometry of the two families in $128$ dimensions: the median effective rank is $r_E=4.48$ in family I versus $23.44$ in family II.
In family I, the $m$ shared coordinates amplify cross-directional coupling as $m$ grows, concentrating gradient energy into a low-effective-rank cone while generating dense cross-frequency cascades.
In family II, fixing the off-diagonal inner product at $4$ distributes gradient energy uniformly across directions and keeps cross-frequency interactions sparse.

As shown in \cref{tab:dim}, $\ntwo$ maintains a consistent reduction of approximately $82\%$ in real output coefficients relative to both $\ftwo$ and $\fstar$ in $128$ dimensions ($7{,}572$ vs.\ $41{,}498$ in family I; $512$ vs.\ $2{,}808$ in family II).
In the strongly coupled $128$-dimensional family I, \cref{fig:dim}(b) shows that the two-step correction reduces the number of quadratic interactions by a factor of $41.6$ relative to $\fstar$ ($2.30\times10^6$ vs.\ $9.59\times10^7$), enabling $\ntwo$ to achieve a $4.5\times$ total-time speedup over $\fstar$ ($1{,}157.63$ vs.\ $5{,}218.44$~ms) and match $\ftwo$ ($1{,}169.82$~ms, ratio $0.99$), with output evaluation cut by $42.9\%$ ($424.82$ vs.\ $744.06$~ms; solve times $732.81$ vs.\ $425.76$~ms).
In the weakly coupled $128$-dimensional family II, nonlinear interactions are already modest ($9.11\times10^5$ for $\fstar$ and $7.94\times10^5$ for the two-step methods) and $\ftwo$ requires only $2{,}808$ coefficients, so the neural projection overhead ($227.30$ vs.\ $129.11$~ms solve; $184.43$ vs.\ $158.32$~ms output) yields a total-time ratio of $1.43$ despite the $81.8\%$ parameter compression.
Across all $32$ uniform-tolerance runs, per-process peak resident memory remains modest---at most $122.1$, $102.8$, and $144.7$~MiB for $\fstar$, $\ftwo$, and $\ntwo$, respectively, each attained in $128$-dimensional family I.

\Needspace{16\baselineskip}
\section{Conclusions}\label{sec:end}

This paper developed an a posteriori relative $L^2$ gradient error control framework unifying sparse Fourier and periodic neural Galerkin approximations for stationary fractional Hamilton--Jacobi equations with a quadratic Hamiltonian on the torus.
Under a verifiable local contraction condition, the preconditioned residual yields a certified $L^2$ ball governing branch validation, sharp trial-space attainability thresholds, unified Petrov--Galerkin and center-projection bounds, and ridge-versus-Fourier separation.
Combining two truncated preconditioned corrections (with an $O(m^2N_h)$ second-moment remainder bound) and products of analytic periodic profiles admitting closed-form gradient inner products avoids repeated nonlinear solves and grid assembly.
Across benchmarks up to $128$ dimensions at matched accuracy, $\ntwo$ consistently achieves certification, cuts outer real coefficients by $82\%$--$87\%$, and reduces total runtime by up to $31.6\%$ over $\ftwo$ and $4.5\times$ over $\fstar$ when coupling or batch evaluation dominates.

Several directions warrant further investigation.
First, because assembling the correction center in Fourier coordinates and projecting it onto candidate blocks dominates solve time under weak coupling, direct profile-to-profile nonlinear pairing operators would bypass intermediate Fourier expansion altogether.
Second, combining the local contraction test with parameter continuation could extend certified gradient control to weaker diffusion, stronger nonlinearities, and nonquadratic Hamiltonians.
Finally, adaptive direction discovery for unstructured loads and time-stepping extensions would broaden the framework to time-dependent fractional Hamilton--Jacobi equations and nonlocal mean field games.

\interlinepenalty=10000
\bibliographystyle{siamplain}
\bibliography{main}
\end{document}